\documentclass[12pt]{amsart}
\usepackage{amsmath,amssymb,latexsym,cancel,rotating}

\numberwithin{equation}{section}

\newtheorem{theorem}{Theorem}[section]

\theoremstyle{definition}

\newtheorem{remark}[theorem]{Remark}

\newtheorem{definition}[theorem]{Definition}

\input xy
\xyoption{poly}
\xyoption{2cell}
\xyoption{all}

\def\Ext{\text{Ext}}

\def\End{\text{End}}

\def\dim{\operatorname{dim}}
\def\rad{\text{rad}}

\def\soc{\text{Soc}}

\def\ZZ{\mathbb{Z}}

\def\Ext{\operatorname{Ext}}

\def\e{\mathbf{e}}

\def\b{\mathbf{b}}

\renewcommand{\eqref}[1]{{\rm (\ref{#1})}}

\begin{document}

\title[A note on quantum cluster characters for acyclic valued quivers]
{A note on quantum cluster characters for acyclic valued quivers}

\author{Xueqing Chen, Ming Ding and Fan Xu}
\address{Department of Mathematics,
 University of Wisconsin-Whitewater\\
800 W. Main Street, Whitewater, WI 53190. USA}
\email{chenx@uww.edu (X. Chen)}
\address{School of Mathematics and Information Science\\
Guangzhou University, Guangzhou 510006, P. R. China}
\email{dingming@gzhu.edu.cn (M.Ding)}
\address{Department of Mathematical Sciences\\
Tsinghua University\\
Beijing 100084, P.~R.~China} \email{fanxu@mail.tsinghua.edu.cn
(F. Xu)}

%\date{April 10, 2010}

\maketitle

\begin{abstract}
Let $Q$ be an acyclic valued quiver. We prove that
the algebra generated by all quantum cluster characters is
exactly the  corresponding specialized quantum cluster algebra.
\end{abstract}

%\tableofcontents

\section{Introduction}
Quantum cluster algebras  were introduced in \cite{berzel}  to study
the dual canonical basis.  A quantum cluster algebra   is generated by a
set of generators called the cluster variables inside an
ambient skew-field $\mathcal{F}$. Specializing $q$ to $1$, the
quantum cluster algebras are exactly cluster algebras which were
invented in \cite{ca1}\cite{ca2}.

Since cluster algebras appeared, their close link to quiver representations has been widely studied.
One interesting viewpoint is to interpret cluster algebras in terms of Hall algebras of quiver representations. This viewpoint
was developed in  \cite{caldchap}, where the
Caldero-Chapoton map (or character) was invented. Then
the multiplication formulas (e.g. see \cite{CK2005}\cite{Hubery}\cite{XX}\cite{X})
of Caldero-Chapoton characters become important, especially in the
construction of integral bases of cluster algebras (e.g. see
\cite{CK2005}\cite{DXX}).

In \cite{rupel}\cite{Qin2012}\cite{rupel2}, the authors obtained a quantum analogue of the
Caldero-Chapoton map (or character), which is crucial for the study of quantum
cluster algebras. Unlike in the cluster algebras, it does not
generally hold that $X_{N}X_{M}=|k|^{\pm\frac{1}{2}d_{N\oplus
M}}X_{N\oplus M}$ for any $d_{N\oplus M}\in \ZZ$.  A natural
problem  is to ask if $X_{N\oplus M}$ is in the corresponding specialized quantum cluster
algebra. In  \cite{D},  this aim was
achieved
for every quiver $Q$ of finite type by establishing a multiplication formula.

In this note, we will extend the result to any acyclic valued
quiver.

\section{Preliminaries}

\subsection{Quantum cluster algebras}
 For two positive integers
$m$ and $n$ with $m\ge n$,  let $\widetilde{B}=(b_{ij})$ be an~$m\times n$ integer matrix with its principal part (the upper $n\times n$ submatrix) being a skew-symmetrizable matrix $B$. The coefficient matrix
in $\widetilde{B}$ is the submatrix composed of the last $m-n$ rows.

An $m\times m$  skew-symmetric integer matrix $\Lambda $ can be chosen to make $\widetilde{B}^{T}\Lambda=\begin{bmatrix} D & {\bf{0}} \end{bmatrix}$ for some integer diagonal
 matrix  $D$ with positive diagonal entries. The pair $(\widetilde{B},\Lambda)$ is then called a compatible pair. For later use for a given compatible pair $(\widetilde{B},\Lambda)$,
 we denote $D=\operatorname{diag}(d_1, d_2, \dots, d_n)$ and
$\widetilde{B}=\begin{bmatrix}  {\bf{b}}_1 & {\bf{b}}_2 &\dots &{\bf{b}}_n \end{bmatrix}$ with
${\bf{b}}_j \in \mathbb{Z}^m $ for $ 1\leq j \leq n$.

Note that one can identify the skew-symmetric $m\times m$ matrix $\Lambda=(\lambda_{ij})$ with the bilinear form still denoted by
 $\Lambda:\mathbb{Z}^m\times\mathbb{Z}^m\rightarrow \mathbb{Z}$ which satisfies the compatibility
condition with  $\widetilde{B}$, i.e.,
$$
	\Lambda({\bf{b}}_j, {\bf{e}}_i)=\delta_{ij}d_j \quad ( 1\leq i \leq m,  1\leq j \leq n)
$$
where $\e_i$ is the $i$-th unit vector in $\mathbb{Z}^m$ for any $  1\leq i \leq m$. This identification is achieved through $\lambda_{ij}:=\Lambda(\e_i,\e_j).$

Let $q$ be a formal variable and denote the ring of integer Laurent polynomials
in the variable $q^{\frac{1}{2}}$ by $\mathbb{Z}[q^{ \pm {\frac{1}{2}}}]$. The based quantum torus $\mathcal{T}=\mathcal{T}(\Lambda)$ is defined as the $\mathbb{Z}[q^{ \pm {\frac{1}{2}}}]$-algebra with a
distinguished  $\mathbb{Z}[q^{ \pm {\frac{1}{2}}}]$-basis $\{ {X^{\e}}: {\e}\in\mathbb{Z}^m \}$ and the multiplication
$$X^{\e} X^{\bf{f}}=q^{\frac{\Lambda({\bf{e}}, {\bf{f}})}{2}} X^{{\bf{e}} +{\bf{f}}} , \quad (\e, {\bf{f}} \in \mathbb{Z}^m).$$

For any $ 1\leq i \leq m$, denote $X_i:=X^{\e_i}$, then as a  $\mathbb{Z}[q^{ \pm {\frac{1}{2}}}]$-algebra,  $\mathcal{T}$
is generated by the elements $X_i$ and their inverses subject to the quasi-commutative relations
$$
	{X_i}{X_j} = {q^{{\lambda _{ij}}}}{X_j}{X_i}
$$
for $ 1\leq i,j \leq m$.

\begin{definition}\label{def of generalized seed}
With the above notations,  the triple $\big(\widetilde{\mathbf{X}},\Lambda,\widetilde{B}\big)$ is called a quantum seed where
the set  $\mathbf{X}=\{X_{1},X_2,\ldots,X_{n}\}$ is the cluster,
elements $X_i$ for $ 1\leq i \leq n$ are called quantum cluster variables and elements $X_{i}$ for $n+1\leq i\leq m$ are called frozen variables.
\end{definition}

For any real number $a$, define the function
\begin{gather*}
[a]_+:=
 \begin{cases}
 a,  &\text{if}\quad a\geq 0;
 \\
0,  & \text{if}\quad a< 0.
 \end{cases}
\end{gather*}

\begin{definition}
The mutation of a quantum seed $\big(\widetilde{\mathbf{X}},\Lambda,\widetilde{B}\big)$ in the direction $1\leq k\leq n$ is the quantum seed \smash{$\mu_k\big(\widetilde{\mathbf{X}},\Lambda,\widetilde{B}\big):=\big(\widetilde{\mathbf{X}}',
\Lambda',\widetilde{B}'\big)$}, where
\begin{enumerate}\itemsep=0pt
\item the set $\widetilde{\mathbf{X}}':=(\widetilde{\mathbf{X}}- \{X_k\})\cup\{X'_{k}\}$ with
\begin{equation*}\label{(er)}
X'_k=X^{-\e_k+[\b_k]_+}+X^{-\e_k+[-\b_k]_+};
\end{equation*}
\item
the matrix $\widetilde{B}':=\mu_k\big(\widetilde{B}\big)$ is defined by
\begin{gather*}\label{(B)}
b'_{ij}=
 \begin{cases}
 -b_{ij}, &\text{ if }  i=k \text{ or } j=k;
 \\
b_{ij}+\displaystyle\frac{|b_{ik}|b_{kj}+b_{ik}|b_{kj}|}{2}, &\text{otherwise};
 \end{cases}
\end{gather*}
\item
the skew-symmetric matrix $\Lambda':=\mu_k\big(\Lambda\big)$ is defined by
\begin{gather*}\label{(A)}
	\lambda'_{ij}=
	\begin{cases}
		\lambda_{ij}, &\text{ if } i,j\ne k;
		\\
		- {\lambda _{ij}} + \sum\limits_{t = 1}^m {{{[{b_{ti}}]}_ + }{\lambda _{tj}}} , &\text{ if } i= k, j\ne k.
	\end{cases}
\end{gather*}
\end{enumerate}
\end{definition}

Two quantum seeds are called mutation-equivalent if one can be obtained from the other by a sequence of mutations. Denote the skew-field of fractions of $\mathcal{T}$  by $\mathcal{F}$ and put
$$\mathop{\mathbb{ZP}}:=\mathbb{Z}[q^{ \pm {\frac{1}{2}}}]\langle X^{\pm 1}_{n+1},\ldots,X^{\pm 1}_m \rangle.$$

\sloppy\begin{definition}\label{def of gca}
Given an initial quantum seed $\big(\widetilde{\mathbf{X}}, \Lambda, \widetilde{B}\big)$, the quantum cluster algebra $\smash{\mathcal{A}\big(\widetilde{\mathbf{X}}, \Lambda, \widetilde{B}\big)}$ is the $\mathop{\mathbb{ZP}}$-subalgebra of~$\mathcal{F}$ generated by all quantum cluster variables from all quantum seeds mutation-equivalent to $\smash{\big(\widetilde{\mathbf{X}},\Lambda,\widetilde{B}\big)}$.
\end{definition}
Note that the classical cluster algebra can be recovered by setting $q=1$.

Denoted by   $\Gamma\big(\widetilde{\mathbf{X}}, \Lambda,\widetilde{B}\big)$ the directed graph associated to a quantum seed~$\big(\widetilde{\mathbf{X}}, \Lambda,\widetilde{B}\big)$ with vertices $\{1,2,\cdots, n\}$ and the directed edge from $i$ to $j$ if $b_{ij}>0$.
 A   quantum seed $\big(\widetilde{\mathbf{X}},\Lambda,\widetilde{B}\big)$ is called acyclic if $\Gamma\big(\widetilde{\mathbf{X}},\Lambda,\widetilde{B}\big)$ does not contain any oriented cycle.
A quantum cluster algebra is called acyclic if it has an acyclic  quantum seed.

\begin{theorem}\cite{berzel}\label{upp}
Let $\big(\widetilde{\mathbf{X}},\Lambda,\widetilde{B}\big)$ be acyclic, then
$${\mathcal{A}\big(\widetilde{\mathbf{X}}, \Lambda, \widetilde{B}\big)}=\bigcap_{l=1}^n
\mathbb{ZP}[X_1^{\pm 1}, \ldots, (X_l^{\prime})^{\pm 1},\ldots,  X_n^{\pm 1}] \bigcap \mathbb{ZP}[X_1^{\pm 1}, \ldots, X_n^{\pm 1}].$$
\end{theorem}
\begin{remark}\label{upp1}
The same equality holds after specializing $q^{\frac{1}{2}}$
to the positive square root of a prime power and extending scalars to $\mathbb{Q}(q^{\frac{1}{2}})$.
\end{remark}
\subsection{The quantum Caldero-Chapoton map}

Let $k$ be a finite field with cardinality $|k|=q$ and $m\geq n$ be
two positive integers. Let $\Delta$ be a valued graph without vertex
loops and with vertex set $\{1,2,\ldots,m\}$. The edges of $\Delta$
are of the form $\xymatrix{i\ar@{-}[r]^{(a_{ij},a_{ji})} & j}$, in
which the positive integers $a_{ij}$ form a symmetrizable matrix.

Let $\widetilde{Q}$ be an orientation of $\Delta$ containing no
oriented cycles: that is, we replace each valued edge by a valued
arrow. Thus $\widetilde{Q}$ is called a valued quiver. Note that any
finite dimensional basic hereditary $k$-algebra can be obtained by
taking the tensor algebra of the $k$-species associated to
$\widetilde{Q}$. In what follows we will denote by
$\widetilde{\mathcal{S}}$ the
 $k$-species of type $\widetilde{Q}$ in the sense of
\cite{Hubery}, which identified a $k$-species with its corresponding
tensor algebra.

The full subquiver $Q$ on the vertices $1,\ldots,n$ is called the
principal part of $\widetilde{Q}$, with the corresponding
$k$-species denoted by $\mathcal{S}$. Denote by $S_i$, $P_i$ and $I_i$ the $i$-th simple, projective and injective representation of the species $\widetilde{\mathcal{S}}$ for $1 \leq i \leq m$, respectively.

Let $\widetilde{B}$ be the $m\times n$ matrix associated to the
quiver $\widetilde{Q}$ whose entry in position $(i,j)$ given by
$$
b_{ij}=\dim_{\End_{\widetilde{\mathcal{S}}}(S_{i})^{op}}\Ext^{1}_{\widetilde{\mathcal{S}}}(S_{i},S_{j})-
\dim_{\End_{\widetilde{\mathcal{S}}}(S_{i})}\Ext^{1}_{\widetilde{\mathcal{S}}}(S_{j},S_{i})
$$
for $1\leq i\leq m$, $1\leq j\leq n$. Denote by $\widetilde{I}$ the
left $m\times n$ submatrix of the identity matrix of size $m\times
m$.

By \cite{rupel}, we can assume that there exists some anti-symmetric
$m\times m$ integer matrix $\Lambda$ such that
\begin{align*}
\Lambda(-\widetilde{B})=\begin{bmatrix}D_n\\0
\end{bmatrix},
\end{align*}
where $D_n=diag(d_1,\cdots,d_n)$ where $d_i\in \mathbb{N}$ for
$1\leq i\leq n$. Let $\widetilde{R}=\widetilde{R}_{\widetilde{Q}}$
be the $m\times n$ matrix with its entry in position $(i,j)$ is
\[
\widetilde{r}_{ij}:=\mathrm{dim}_{\End_{\widetilde{\mathcal{S}}}(S_{i})}\Ext^{1}_{\widetilde{\mathcal{S}}}(S_j,S_i)
\] for $1\leq i\leq m$, $1\leq j\leq n$ respectively. And define
$\widetilde{R}^{'}:=\widetilde{R}_{\widetilde{Q}^{op}}.$
 Denote the principal parts of
the matrices $\widetilde{B}$ and $\widetilde{R}$ by $B$ and $R$
respectively. Note that
$\widetilde{B}=\widetilde{R}^{'}-\widetilde{R}$ and $B=R^{'}-R$.

Let $\mathcal C_{Q}$ be the cluster category (see \cite{BMRRT}) of
the valued quiver $Q$. We note that each object $M$ in $\mathcal
C_Q$ can be uniquely decomposed in the following way:
$$M=M_0\oplus P_M[1]$$
where $M_0$ is a $\mathcal{S}$-module and $P_M$ is a projective
module. Let $P_M=\bigoplus_{1\leq i \leq n}m_iP_i.$ We extend the
definition of the dimension vector $\mathrm{\underline{dim}}$ on
modules in $\mathrm{mod}\mathcal{S}$ to objects in $\mathcal C_Q$
by setting
$$\mathrm{\underline{dim}}M=\mathrm{\underline{dim}}M_0-(m_i)_{1\leq i \leq n}.$$
The Euler form on $\mathcal{S}$-modules $M$ and $N$ is given by
$$\langle M,N\rangle=\mathrm{dim}_{k}\mathrm{Hom}_{\mathcal{S}}(M,N)-\mathrm{dim}_{k}\mathrm{Ext}^{1}_{\mathcal{S}}(M,N).$$
Note that the Euler form only depends on the dimension vectors of
$M$ and $N$ and the matrix representing this form is
$(I_{n}-R^{tr})D_n=D_n(I_{n}-R^{'})$.

The quantum Caldero-Chapoton map of an acyclic valued quiver $Q$ has been
defined as follows  (e.g. see \cite{rupel}\cite{Qin2012}\cite{rupel2}\cite{DingXuZhang}):
$$X_?: \mathrm{Obj}\ \mathcal C_{\widetilde{Q}}\longrightarrow \mathcal{T}$$

(1)\ If $M$ is a $\mathcal{S}$-module, then
                    $$
                       X_{M}=\sum_{\underline{e}} |\mathrm{Gr}_{\underline{e}} M|q^{-\frac{1}{2}
\langle
\underline{e},\underline{m}-\underline{e}\rangle}X^{-\widetilde{B}\underline{e}-(\widetilde{I}-\widetilde{R}^{'})\underline{m}};$$

(2)\ If $M$ is a $\mathcal{S}$-module and $P$ is a projective
$\widetilde{\mathcal{S}}$-module, then
                    $$
                       X_{M\oplus P[1]}=\sum_{\underline{e}} |\mathrm{Gr}_{\underline{e}} M|q^{\frac{1}{2}
\langle
\underline{p}-\underline{e},\underline{m}-\underline{e}\rangle}X^{-\widetilde{B}\underline{e}-(\widetilde{I}-\widetilde{R}^{'})\underline{m}+\underline{\mathrm{dim}} P/\rad
P},
                    $$
where $
\underline{\mathrm{dim}} M= \underline{m}$ and
$\mathrm{Gr}_{\underline{e}}M$ denotes the set of all submodules $V$
of $M$ with $\underline{\mathrm{dim}} V= \underline{e}$. We note
that
$$
X_{P[1]}=X^{\underline{\mathrm{dim}} P/\rad
P}=X^{\underline{\mathrm{dim}}\soc I}=X_{I[-1]}.
$$
for any projective $\widetilde{\mathcal{S}}$-module $P$ and
injective $\widetilde{\mathcal{S}}$-module $I$ with $\soc I=P/\rad
P.$

 Let $\mathcal{A}_{q}(Q)$ be the corresponding specialized
quantum cluster algebra of $Q$ with coefficients. Then the main
theorem in \cite{Qin2012}\cite{rupel2} shows that $\mathcal{A}_{q}(Q)$ is the
$\mathbb{ZP}$-subalgebra of $\mathcal{T}$  generated by
$$\{X_M| M\ \text{is an indecomposable rigid $\mathcal{S}$-module}\}\cup$$$$
\{X_{P_i[1]},1\leq i\leq n|P_i\ \text{is an indecomposable projective
$\widetilde{\mathcal{S}}$-module}\}.$$

\section{The main result}
Denote by $$\mathbb{QP}=\mathbb{Q}(q^{\frac{1}{2}})\langle X_{n+1}^{\pm 1}, \ldots, X_m^{\pm 1}\rangle$$
the frozen quantum torus.
Let $\mathcal{A}_q (Q)$ be the specialized quantum cluster algebra over
 $\mathbb{QP}$ and
$$\mathcal{AH}_q(Q)=\mathbb{QP}\langle X_{M\oplus P[1]}| M\in \text{mod} \mathcal{S}, P \in\text{proj} \widetilde{\mathcal{S}}\rangle.$$
\begin{theorem}
With the above notations, we have
$$\mathcal{A}_q(Q)=\mathcal{AH}_q (Q).$$
\end{theorem}
\begin{proof}
Obviously, we have $\mathcal{A}_q(Q)\subseteq \mathcal{AH}_q(Q)$. In order to show $\mathcal{AH}_q(Q) \subseteq \mathcal{A}_q(Q)$, by \cite[Corollary 4.10]{cdz}, we only need to prove $X_M\in \mathcal{A}_q(Q)$ for any representation $M$ of $\mathcal{S}$.

Let
$\underline{\operatorname{dim}} M=(m_1, \ldots, m_n)$, and denote by $\operatorname{dim}M=\sum_{i=1}^n m_i$. We prove the statement by induction on $\operatorname{dim}M$. When $\operatorname{dim}M=1$, we have $X_M=X_{S_i}$ for some $1\leq i \leq n$, the statement is true. Assume the statement is true for $1 \leq \operatorname{dim}M \leq k$. When $\operatorname{dim}M=k+1$, we have the following two cases.

\textbf{Case I.} If $M\simeq S_i^{\oplus k+1}$ for some $1\leq i \leq n$, obviously the statement follows.

\textbf{Case II.} If $M\not \simeq  S_i^{\oplus k+1}$, there exist $1\leq i \neq j \leq n$ such that $m_im_j\neq 0$. By \cite[Theorem 5.7 and Corollary 4.10]{cdz}, we have
$$X_{P_i[1]}X_M=\sum_{[F], [P^{\prime}], P^{\prime} \not\simeq P} \alpha_{F, P^{\prime}}X_F X_{P^{\prime}[1]}+\sum_{[G], [I^{\prime}], I^{\prime} \not\simeq I} \beta_{G, I^{\prime}} X_{I^{\prime}[-1]}X_G$$
where $\alpha_{F, P^{\prime}}, \beta_{G, I^{\prime}}\in \mathbb{Q}(q^{\frac{1}{2}})$. Note that $\operatorname{dim}F <\operatorname{dim}M$, $\operatorname{dim}G< \operatorname{dim} M$. By induction, we have $X_F, X_G\in \mathcal{A}_q(Q)$. Thus
$X_{P_i[1]}X_M \in \mathcal{A}_q(Q)$. Note that $Q$ is acyclic, by~Theorem \ref{upp} and Remark \ref{upp1}, we have
$$\mathcal{A}_q(Q)=\bigcap_{l=1}^n
\mathbb{QP}[X_1^{\pm 1}, \ldots, (X_l^{\prime})^{\pm 1},\ldots,  X_n^{\pm 1}] \bigcap \mathbb{QP}[X_1^{\pm 1}, \ldots, X_n^{\pm 1}] $$
where $X_l^{\prime}=X_{S_l}$ for $1 \leq l \leq n$.

It follows that $$X_M\in \bigcap_{l\neq i}
\mathbb{QP}[X_1^{\pm 1}, \ldots, (X_l^{\prime})^{\pm 1}, \ldots, X_n^{\pm 1}] \bigcap \mathbb{QP}[X_1^{\pm 1}, \ldots, X_n^{\pm 1}].$$
Similarly, we can prove that $$X_M\in \bigcap_{l\neq j}
\mathbb{QP}[X_1^{\pm 1}, \ldots, (X_l^{\prime})^{\pm 1}, \ldots, X_n^{\pm 1}] \bigcap \mathbb{QP}[X_1^{\pm 1}, \ldots, X_n^{\pm 1}].$$
Thus
$$X_M\in \bigcap_{l=1}^n
\mathbb{QP}[X_1^{\pm 1}, \ldots, (X_l^{\prime})^{\pm 1},\ldots,  X_n^{\pm 1}] \bigcap \mathbb{QP}[X_1^{\pm 1}, \ldots, X_n^{\pm 1}].$$
Hence, $X_M\in \mathcal{A}_q(Q).$
This completes the proof.
\end{proof}

\section*{Acknowledgments}
This work was supported by NSF of China (No. 12371036).
\section*{Declaration on the use of AI}
The authors declare that no Artificial Intelligence (AI) tools were used to generate the original results or proofs in this article.

\end{document}